\documentclass[12pt,reqno]{amsart}
\usepackage[T1]{fontenc}
\usepackage[english]{babel}
\usepackage{amsmath,amsthm,amssymb,times}
\usepackage[letterpaper,margin=1.2in]{geometry}
\usepackage{microtype,needspace,tikz}
\usepackage[bookmarksnumbered,hidelinks]{hyperref}
\hypersetup{pdftitle={Spectral dynamics for the Grigorchuk group},
pdfauthor={Hongyi Liu and Wei He},pdfkeywords={Grigorchuk group, Koopman representation, projective spectrum, Julia set, spectral dynamical map, Dirichlet boundary conditions}}

\allowdisplaybreaks[1]
\numberwithin{equation}{section}
\newtheorem{thm}{Theorem}[section]
\newtheorem{prop}[thm]{Proposition}
\newtheorem{lem}[thm]{Lemma}
\newtheorem{cor}[thm]{Corollary}
\theoremstyle{definition}
\newtheorem{exa}[thm]{Example}
\theoremstyle{remark}
\newtheorem{rem}[thm]{Remark}
\newcommand{\C}{\mathbb C}
\newcommand{\R}{\mathbb R}
\newcommand{\N}{\mathbb N}
\newcommand{\PP}{\mathbb P}
\newcommand{\G}{\mathcal G}
\newcommand{\HH}{\mathcal H}
\newcommand{\FF}{\mathcal F}
\newcommand{\JJ}{\mathcal J}
\newcommand{\KK}{\mathcal K}
\newcommand{\Om}{\Omega}
\newcommand{\RR}{\widetilde R}
\newcommand{\bw}{\mathbf w}
\newcommand{\bx}{\mathbf x}

\newcommand{\dd}{\mathrm d}
\newcommand{\tp}{\mathsf T}
\newcommand{\aff}{\mathrm{aff}}
\newcommand{\eps}{\varepsilon}
\newcommand{\infd}{d_\infty}
\newcommand{\calD}{\mathcal D}
\newcommand{\Mdir}{M^{\rm D}}

\newcommand{\triple}[3]{[#1:#2:#3]_{\!*}}
\newcommand{\ap}{\alpha}
\newcommand{\jf}{\JJ_{\aff}}
\newcommand{\sigp}{\sigma_{\rm p}}
\begin{document}

\title{Spectral dynamics for the Grigorchuk group}
\author[H. Liu]{Hongyi Liu}
\address{Hongyi Liu, School of Mathematics, Southeast University,\newline Nanjing, Jiangsu 211189, China}
\email{hongyiliu@seu.edu.cn}
\author[W. He]{Wei He}
\address{Wei He (corresponding author), School of Mathematics, Southeast University,\newline Nanjing, Jiangsu 211189, China}
\email{hewei@seu.edu.cn}
\begin{abstract}
We study the five-term pencil of the boundary Koopman representation of the
Grigorchuk group with independent complex coefficients. We prove that its
projective spectrum is the closure of the finite-level spectra and is strictly
contained in the Julia set of the cubic spectral dynamical map of Goldberg and
Yang. With their convention for iteration, the Julia set equals the extended
indeterminacy set. We identify the difference between the Julia set and the
spectrum by imposing Dirichlet conditions on finite paths and on a half-line.
This difference is a countable union of smooth complex hypersurfaces in the
resolvent set. An endpoint recursion certifies each invertible pencil at a finite
level and gives a semiconjugacy to a quadratic map of $\C^3$. A weighted
volume estimate and Harnack's principle give the finite-level approximation
for complex coefficients.


\end{abstract}
\maketitle

\section{Introduction}

Let $\pi$ be the Koopman representation of the first Grigorchuk group $\G$
on the boundary of the rooted binary tree with the uniform Bernoulli
measure. For its four standard generators $a,b,c,d$ consider the tuple
$B_\pi=(I,\pi(a),\pi(b),\pi(c),\pi(d))$ and the pencil
\[
 B(z)=z_0I+z_1\pi(a)+z_2\pi(b)+z_3\pi(c)+z_4\pi(d).
\]
Following Yang \cite{Yang09}, write
\[
 S=p(B_\pi)=\{[z]\in\PP^4:B(z)\text{ is not invertible}\},
 \qquad \Om=p^c(B_\pi)=\PP^4\setminus S .
\]
Here $\PP^k=\PP^k(\C)$. Invertibility always means bounded invertibility.
For $m\ge 0$, let $B_m(z)$ be the restriction to functions of the first
$m$ letters of a boundary word. Put $S_m=\{[z]:\det B_m(z)=0\}$.

A Schur complement for the first letter gives the cubic spectral dynamical map of
Goldberg and Yang \cite{GY}, also studied in \cite[Section~10.3.3]{Yang24}.
Its homogeneous lift is
\begin{equation}\label{cubic}
 \begin{split}
 \ap(z)&=(z_0+z_4)^2-(z_2+z_3)^2,\\
 \RR(z)&=\big(z_0\ap-z_1^2(z_0+z_4),\ z_1^2(z_2+z_3),\
                    z_4\ap,\ z_2\ap,\ z_3\ap\big).
 \end{split}
\end{equation}
Write $R[z]=[\RR(z)]$ when $\RR(z)\ne0$. At a point with $\ap(z)\ne0$
the Schur complement preserves invertibility in both directions.
At a point with $\ap(z)=0$ the next image, if defined, is one of
$[\pm1:1:0:0:0]$. Both points belong to $S$ and both are points of
indeterminacy of $R$. Thus clearing the denominator can send invertible
pencils into the spectrum.

We use the orbit convention of \cite{GY} and
\cite[Definition~10.17]{Yang24}. More precisely, set
\begin{equation}\label{orbit}
 I_n=\{[z]:\RR^{\,n}(z)=0\},\qquad I_\infty=\bigcup_{n\ge1}I_n,
 \qquad E=E(R)=\overline{I_\infty}.
\end{equation}
The lift in \eqref{cubic} is composed without cancellation.
Thus $I_n$ records every orbit that stops on or before the $n$th step,
even if the rational expression for a later iterate admits an extension.
The Fatou set $\FF(R)$ consists of points with an open neighborhood in
$\PP^4\setminus E$ on which the iterates form a normal family. We use
uniform convergence on compact subsets in the Fubini--Study metric.
The Julia set is $\JJ(R)=\PP^4\setminus\FF(R)$.
All closures below are in the usual topology.

Goldberg and Yang \cite{GY} conjectured that $S\subseteq\JJ(R)$.
We prove this inclusion and characterize the points of $\JJ(R)\setminus S$.

\begin{thm}\label{main}
For the boundary Koopman pencil of $\G$ and the lift \eqref{cubic},
\begin{equation}\label{main-eq}
 S=\overline{\bigcup_{m\ge1}S_m}\ \subsetneq\ E=\JJ(R),
 \qquad \FF(R)=\Om\setminus E\ \subsetneq\ \Om .
\end{equation}
The set $\JJ(R)$ has Fubini--Study volume zero. For every $k\ge1$,
using the lift $\RR^{\,k}$ for $R^k$, we have $\JJ(R^k)=\JJ(R)$.
\end{thm}

For example, $p=[1:3:1:0:0]$ lies in $\Om$ since
$\|I+\pi(b)\|\le2$ and $3\pi(a)$ has inverse of norm $1/3$.
Yet $\RR(1,3,1,0,0)=(-9,9,0,0,0)$, so $p\in I_2$.
There are also points of $\Om\cap E$ whose entire forward orbit is defined.

To describe both possibilities, order $B_{n+1}(z)$ as a tridiagonal path
matrix $M_n(z)$ as in Section~\ref{paths}. Its left end stabilizes as the
path grows, giving a half-line operator $M_+(z)$. Let $\Mdir_n$ be the
principal submatrix obtained by deleting the two endpoints of $M_n$, and
let $\Mdir_+$ be the compression of $M_+$ obtained by deleting its first
vertex. These are Dirichlet conditions, with all remaining diagonal
entries unchanged. We write $\sigp$ for the point spectrum.

\begin{thm}\label{boundary}
In the projective resolvent set define
\[
 \calD_n=\{[z]\in\Om:\det\Mdir_n(z)=0\}\quad(n\ge1),\qquad
 \calD_+=\{[z]\in\Om:0\in\sigp(\Mdir_+(z))\}.
\]
Then
\begin{equation}\label{boundary-eq}
 I_\infty\cap\Om=\bigcup_{n\ge1}\calD_n,\qquad
 \JJ(R)\setminus S=\calD_+\cup\bigcup_{n\ge1}\calD_n .
\end{equation}
Every point of $(\JJ(R)\setminus S)\setminus I_\infty$ converges under
iteration to $[0:1:0:0:0]$. The difference $\JJ(R)\setminus S$ is a
countable union of smooth complex hypersurfaces in $\Om$ and has real
Hausdorff dimension six.
\end{thm}

The union in \eqref{boundary-eq} need not be disjoint. For example, at
$[0:1:0:0:0]$ the pencil is $a$. Its path matrices are direct sums of
two-vertex flips. Deleting the first vertex leaves the second isolated
with diagonal zero, so this point lies in every $\calD_n$ and in
$\calD_+$. Section~\ref{gap} exhibits two sequences of finite Dirichlet
zeros converging to a half-line zero with an infinite orbit.

\subsection*{Relation to earlier work}
Bartholdi and Grigorchuk \cite{BG} computed spectra of Hecke type
operators by finite approximation. Grigorchuk and Nekrashevych \cite{GN}
developed the Schur complement method for self-similar groups. The
one-dimensional structure of the Schreier graphs of $\G$ also leads to
Jacobi operators. Grigorchuk, Lenz and Nagnibeda \cite{GLN} obtained
zero-measure Cantor spectra for a class of real anisotropic operators
by this method. Dang, Grigorchuk and Lyubich \cite{DGL} studied the
complex dynamics and spectral measures associated with the
two-dimensional spectral dynamical map for the Grigorchuk group.
The isotropic restriction $z_2=z_3=z_4$ also occurs in the reduction
to the infinite dihedral group in \cite{GY,GrY,Yang24}.

Two issues arise for the full complex pencil. First, the matrices $B_m(z)$
need not be normal. Even if all of them are invertible, the norms of their
inverses must be controlled to decide whether $[z]\in\Om$. Second, the
Schur complement has poles in $\Om$. The role of the lift is already
visible in the dihedral case \cite{GY,Yang23}. The use of backward
orbits of the constant-function spectrum and of regions of coefficient
domination in the Basilica group \cite{LH1,LH2} suggests analogous
constructions here. The poles force us to restrict the admissible
backward orbits. The relation between the third iterate, the full map
and the projective spectrum is also raised in
\cite[Section~3.4]{IAS}.

\subsection*{Method of proof}
We retain just two entries of the inverse at each level. They control
all higher-level inverses once three strict inequalities hold. On the
open set of nonzero edge weights this test reduces to iteration of
\[
 T(A,B,C)=(AB-2,AC-2,A^2-2).
\]
Sections~\ref{poly} and \ref{density} identify the spectrum with the
pullback of an affine Julia set for $T$ and prove finite-level density.
The volume argument is related to the inverse-image estimate in
\cite{LH2}. Here the weight has a pole along a line, and a separate
estimate at successive minima is needed near that line.

In Section~\ref{dynamics} the same two entries give all the limits of the
iterates on the Fatou set. We use a normal family of scalar functions
to prove $S_m\subset E$ for every $m$. Section~\ref{dirichlet} relates
the remaining Julia points to the endpoint boundary conditions.
Section~\ref{backward} gives the two backward-orbit descriptions.

\section{Finite paths and the resolvent test}\label{paths}

\subsection{The action and the Schur complement}
Write $\partial\mathcal T=\{0,1\}^{\N}$, let $\nu$ be the uniform product
measure, and take $\HH=L^2(\partial\mathcal T,\nu)$. We use the action
$\pi(g)f(\xi)=f(g^{-1}\xi)$ and suppress $\pi$ on generators. Under
the unitary identification $\HH\simeq\HH\oplus\HH$ given by the first
letter, the defining recursion reads
\begin{equation}\label{action}
 a=\begin{pmatrix}0&I\\I&0\end{pmatrix},\quad
 b=\begin{pmatrix}a&0\\0&c\end{pmatrix},\quad
 c=\begin{pmatrix}a&0\\0&d\end{pmatrix},\quad
 d=\begin{pmatrix}I&0\\0&b\end{pmatrix}.
\end{equation}
The space $\HH_m$ of functions of the first $m$ letters is reducing for
each of the four unitary operators. The union of the $\HH_m$ is dense,
$S_m\subseteq S_{m+1}\subseteq S$, and
\begin{equation}\label{uniform}
 [z]\in\Om\quad\Longleftrightarrow\quad
 \text{all }B_m(z)\text{ are invertible and }
 \sup_{m\ge1}\|B_m(z)^{-1}\|<\infty .
\end{equation}
Indeed, the inverses in the right-hand condition agree on the nested
subspaces and extend to an inverse on $\HH$. Conversely an inverse on
$\HH$ commutes with the orthogonal projections onto the $\HH_m$.

We use the following invertible linear change of variables throughout the paper. We set
\begin{equation}\label{coords}
 \begin{split}
 u&=z_0+z_2+z_3+z_4,\qquad y=z_1,\\
 \bw=(w_1,w_2,w_3)&=(z_2+z_3,z_2+z_4,z_3+z_4).
 \end{split}
\end{equation}
Let $\sigma\bw=(w_2,w_3,w_1)$, $i(n)=1+(n\bmod 3)$ and $k_n=w_{i(n)}$.
We write $\triple{u}{y}{\bw}$ for a projective point in these
coordinates. In particular $\ap=u(u-2w_1)$.
The first-letter matrix of $B(z)$ is
\[
 \begin{pmatrix}
 (u-w_1)I+w_1 a & yI\\
 yI & z_0I+z_4 b+z_2 c+z_3 d
 \end{pmatrix}.
\]
If $\ap\ne0$, the inverse of its upper left block is
$((u-w_1)I-w_1a)/\ap$. The Schur complement gives the pencil with
parameters
\begin{equation}\label{schur}
 u'=u-\frac{y^2(u-w_1)}{u(u-2w_1)},\qquad
 y'=\frac{y^2w_1}{u(u-2w_1)},\qquad \bw'=\sigma\bw.
\end{equation}
Multiplication by $\ap$ gives \eqref{cubic} in the new coordinates.
On level $m\ge2$ the same calculation gives $B_{m-1}$ at the new
parameters. Two useful identities are
\begin{equation}\label{sums}
 u'+y'=u-\frac{y^2}{u},\qquad
 u'-y'=u-\frac{y^2}{u-2w_1}.
\end{equation}

\subsection{A path model}
Use normalized cylinder indicators as the basis on each level.
For a positive integer $j$, denote by $\nu_2(j)$ the largest $l$ such
that $2^l$ divides $j$. All transposes below are ordinary transposes
unless an adjoint is indicated.

\begin{lem}\label{path}
There is a permutation of the level-$(n+1)$ basis, independent of $z$,
in which $B_{n+1}$ is a symmetric tridiagonal matrix $M_n$ of order
$N_n=2^{n+1}$. Numbering edges from the left, its odd edges have
weight $y$ and edge $2j$ has weight $k_{\nu_2(j)}$. Each diagonal
entry is $u$ minus the weight of the incident even edge, if any.
In particular, with $\eta_n=\delta_{N_n}-\delta_{N_n+1}$ in
$\C^{2N_n}$,
\begin{equation}\label{join}
 M_0=\begin{pmatrix}u&y\\y&u\end{pmatrix},\qquad
 M_{n+1}=M_n\oplus M_n-k_n\eta_n\eta_n^\tp.
\end{equation}
\end{lem}

\begin{proof}
The first level gives $M_0$. Suppose the order on the suffixes at the
previous level has been chosen, keeping the pairs interchanged by $a$
as its odd edges. On the vertices with first letter $1$, the action of
$b,c,d$ gives the previous even edges with the coefficients of $b,c,d$
rotated to $z_4,z_2,z_3$. The corresponding triple is $\sigma\bw$.
For each previous odd pair of suffixes $v,av$, replace that edge by
the path
\[
 1v\ \longleftrightarrow\ 0v\ \longleftrightarrow\ 0av\
           \longleftrightarrow\ 1av .
\]
By \eqref{action} its three weights are $y,w_1,y$. This visits every
vertex once. The new edges at positions $4j-2$ have weight $w_1$,
and those at positions $4j$ inherit the even edges of the preceding
level with the rotated weights. This proves the claimed valuation
rule. Every row sum equals $u+y$, giving the diagonal formula.
The even edge in the middle of $M_{n+1}$ has weight $k_n$.
The two halves have the same internal weights since
$\nu_2(2^n+j)=\nu_2(j)$ for $0<j<2^n$. Including the two diagonal
changes gives \eqref{join}.
\end{proof}

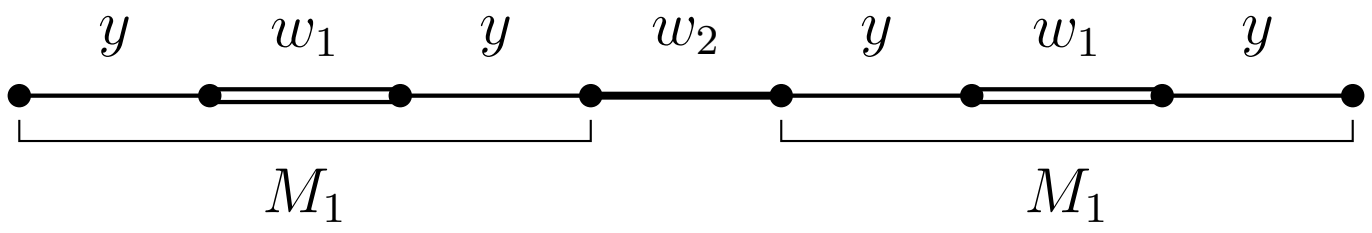
\begin{figure}[ht]
\centering
\begin{tikzpicture}[x=1.26cm,y=1cm,thick]
\foreach \i in {0,2,4,6} {
 \draw (\i,0) -- node[above=3pt] {$y$} (\i+1,0);}
\foreach \i in {1,5} {
 \draw[double, double distance=1.6pt] (\i,0) --node[above=3pt] {$w_1$} (\i+1,0);}
\draw[line width=1.5pt] (3,0)--node[above=3pt] {$w_2$} (4,0);
\foreach \i in {0,...,7} \fill (\i,0) circle(2.2pt);
\foreach \i in {0,4} \draw[thin] (\i,-.16)--(\i,-.3)--node[below=1pt] {$M_1$}(\i+3,-.3)--(\i+3,-.16);
\end{tikzpicture}
\caption{The eight vertices of $M_2$. Joining the two copies of $M_1$
also subtracts $w_2$ from the two central diagonal entries.}
\label{pathfig}
\end{figure}

\subsection{Endpoint entries}
By reversal symmetry, whenever $M_n$ is invertible the principal
submatrix of $M_n^{-1}$ on its two endpoints has the form
\begin{equation}\label{corners}
 G_n=\begin{pmatrix}d_n&-e_n\\-e_n&d_n\end{pmatrix}.
\end{equation}
Put $\Delta=u^2-y^2$ and $h_n=1-2k_nd_n$.

\begin{lem}\label{endpoint}
For $\Delta\ne0$ we have $d_0=u/\Delta$ and $e_0=y/\Delta$.
If $M_n$ is invertible, then
\begin{equation}\label{det}
 \det M_{n+1}=(\det M_n)^2h_n.
\end{equation}
If also $h_n\ne0$, then
\begin{equation}\label{rec}
 e_{n+1}=\frac{k_ne_n^2}{h_n},\qquad
 d_{n+1}=d_n+e_{n+1},\qquad
 \eta_n^\tp M_{n+1}^{-1}\eta_n=\frac{2d_n}{h_n}.
\end{equation}
\end{lem}
\begin{proof}
Set $D=M_n\oplus M_n$. Since $\eta_n^\tp D^{-1}\eta_n=2d_n$,
the rank-one determinant formula gives \eqref{det}. The inverse is
\[
 M_{n+1}^{-1}=D^{-1}+\frac{k_n}{h_n}
                      D^{-1}\eta_n\eta_n^\tp D^{-1}.
\]
The first and last entries of $D^{-1}\eta_n$ are $-e_n$ and $e_n$.
Taking the endpoint submatrix and then the quadratic form on $\eta_n$
proves \eqref{rec}.
\end{proof}

In particular, $\Delta=0$ or the first vanishing $h_n$ detects a
finite-level spectral point. The following converse test uses one
invertible level and the three possible weights of all subsequent joins.

\begin{prop}\label{criterion}
A point belongs to $\Om$ if and only if for some $n\ge0$ the matrix
$M_n$ is invertible and
\begin{equation}\label{test}
 |1-2w_jd_n|>2|w_je_n|\qquad (j=1,2,3).
\end{equation}
On $\Om$, in any local holomorphic choice of representatives,
$d_n$ converges locally uniformly to a holomorphic function $\infd$.
On each compact subset of such a chart there are constants $C,c>0$ with
\begin{equation}\label{decay}
 |e_n|\le C\exp(-c\,2^n),\qquad 1-2w_j\infd\ne0\quad(j=1,2,3).
\end{equation}
\end{prop}

\begin{proof}
Suppose \eqref{test} holds. A higher level is a direct sum $D$ of
copies of $M_n$ together with the joins between consecutive copies.
Write its matrix as $D-VWV^\tp$, where the columns of $V$ are the
differences of the endpoint vectors at the joins, and $W$ is the
diagonal matrix of their weights. The columns have disjoint supports,
so $\|V\|=\sqrt2$. If $A$ is the adjacency matrix of the path on the
joins, then $V^\tp D^{-1}V=2d_nI+e_nA$ and $\|A\|\le2$.
Consequently
\[
 K=I-WV^\tp D^{-1}V
  =(I-2d_nW)\big[I-e_n(I-2d_nW)^{-1}WA\big].
\]
The subtracted term in brackets has norm at most
$2\max_j|w_je_n/(1-2w_jd_n)|<1$. Thus $K^{-1}$ is uniformly bounded
independently of the number of copies. Multiplication verifies
\[
 (D-VWV^\tp)^{-1}
   =D^{-1}+D^{-1}VK^{-1}WV^\tp D^{-1}.
\]
This proves the uniform bound in \eqref{uniform}, including when a
join has zero weight. The lower levels are reducing restrictions.

Conversely, on a compact subset of the resolvent chart all singular
values of all $M_n$ lie in an interval $[b,L]$ with $0<b<L$.
This follows from the bounds for $B$ and $B^{-1}$ on that compact set.
In the expansion
\[
 M_n^{-1}=L^{-2}\sum_{\ell=0}^\infty
       (I-L^{-2}M_n^*M_n)^\ell M_n^*
\]
the $\ell$th term has bandwidth at most $2\ell+1$ and norm at most
$L^{-1}(1-b^2/L^2)^\ell$, including the prefactor. The endpoints
are $2^{n+1}-1$ steps apart. Only the tail starting at
$\ell=2^n-1$ can contribute to $e_n$, which proves its decay.
Equation~\eqref{rec} now gives locally uniform convergence of $d_n$.

If $1-2w_j\infd=0$ at a point, then $\infd\ne0$ and $h_n\to0$
along $i(n)=j$. The last identity in \eqref{rec} contradicts the uniform
inverse bound. This proves \eqref{decay}, and \eqref{test} holds for all
large $n$.
\end{proof}

Under a change of representative $z\mapsto\lambda z$, the functions
$d_n,e_n,\infd$ scale by $\lambda^{-1}$. We use their zero sets and
homogeneous combinations on projective space.

\section{A polynomial factor of the spectral dynamical map}\label{poly}

Put $U_*=\{[z]:yw_1w_2w_3\ne0\}$. On this set define $X:U_*\to\C^3$ by
\begin{equation}\label{X}
 X_j=\frac{u^2-y^2-2uw_j}{yw_j},\qquad j=1,2,3.
\end{equation}
Consider the polynomial map and the closed set
\begin{equation}\label{T}
 \begin{split}
 T(A,B,C)&=(AB-2,AC-2,A^2-2),\\
 \KK&=\{\bx\in\C^3:\min_{1\le j\le3}|(T^n\bx)_j|\le2
                                  \text{ for every }n\ge0\}.
 \end{split}
\end{equation}
The definition of $\KK$ allows the coordinate of small modulus to change
from step to step. It imposes no uniform bound on the other coordinates.

\begin{thm}\label{factor}
On $U_*\cap\{\ap\ne0\}$ one has $X\circ R=T\circ X$. Moreover,
\begin{equation}\label{spectralT}
 S\cap U_*=X^{-1}(\KK),\qquad
 S\setminus U_*=\left(\bigcup_{m\ge1}S_m\right)\setminus U_* .
\end{equation}
\end{thm}

\begin{proof}
Fix $\bw$ with all entries nonzero. Write $A_j=1/w_j$ and
\[
 r_0=\Delta/y,\qquad t_0=u/y,\qquad
 X_{n,j}=A_jr_n-2t_n,\qquad x_n=X_{n,i(n)} .
\]
Starting with $(r_0,t_0)$, define polynomial iterates by
\begin{equation}\label{rt}
 r_{n+1}=r_nx_n,\qquad t_{n+1}=t_nx_n+1 .
\end{equation}
Then $X_{0,j}=X_j$ and
\begin{equation}\label{iterX}
 X_{n+1,j}=x_n X_{n,j}-2,\qquad
 T^n X=\sigma^n(X_{n,1},X_{n,2},X_{n,3}).
\end{equation}
Here and below $\sigma$ rotates any ordered triple to the left.
When $\ap\ne0$, substitution of \eqref{sums} gives
\[
 \frac{(u')^2-(y')^2}{y'}=r_0 x_0,\qquad
 \frac{u'}{y'}=t_0 x_0+1 .
\]
Since the weights rotate in \eqref{schur}, these identities prove the
semiconjugacy.

As long as $M_n$ is invertible, $e_n\ne0$ on $U_*$ and
\begin{equation}\label{align}
 r_n=1/e_n,\qquad t_n=d_n/e_n,\qquad
 x_n=h_n/(k_ne_n).
\end{equation}
This follows by induction from \eqref{rec}. In fact one has the
determinant identity
\begin{equation}\label{detpoly}
 \det M_n=y^{2^n}\left(\prod_{\ell=0}^{n-1}
              k_\ell^{\,2^{n-1-\ell}}\right) r_n .
\end{equation}
For $n=0$ this is $\Delta=yr_0$. At nonsingular levels
$r_{n+1}=h_nr_n^2/k_n$, and \eqref{det} proves the induction step.
The identity extends to all of $U_*$ by continuity, since for a fixed
number of levels the excluded determinants are monic in $u$.

If $r_0=0$, then $t_0=\pm1$, and $T X=(2,2,2)$. If $x_n=0$, then
$T^{n+1}X=(-2,-2,-2)$, followed by the fixed point $(2,2,2)$.
Neither case can be preceded by a triple of minimum modulus $m>2$,
since the next minimum would be at least $m^2-2>m$.
Thus at the first occurrence of a minimum greater than $2$,
\eqref{align} is valid and this inequality is precisely \eqref{test}.
Conversely, on $\Om\cap U_*$ Proposition~\ref{criterion} gives such an
iterate. This proves the first equality in \eqref{spectralT}.

Finally suppose that $yw_1w_2w_3=0$ and every $M_n$ is invertible.
Then $e_n=0$ either from the start or after at most three joins.
Thereafter $d_n$ is constant. Each weight occurs in the next three
joins and all $h_n$ are nonzero. Hence \eqref{test} holds.
\end{proof}

\begin{exa}\label{asym}
For $y=1$, $\bw=(1,2,3)$ and $u=1+\sqrt2$, one has
$\Delta=2u$ and $h_0=0$. Thus $[\sqrt2-2:1:0:1:2]\in S_2\setminus S_1$.
All three weights are distinct and the first coordinate of $X$ vanishes.
In contrast, if $w_1=w_2=w_3\ne0$ and $y\ne0$, then $X$ lies on the
diagonal. The map there is $x\mapsto x^2-2$, the Chebyshev
normalization that occurs in the isotropic problem.
\end{exa}

\section{Finite-level approximation for complex coefficients}\label{density}

We first prove a volume estimate for the two coordinates in
\eqref{rt}. It will provide the dense set of resolvent points needed
in the approximation argument. Planar area is denoted by $\dd A$.

\begin{lem}\label{volume}
Fix $A_1,A_2,A_3\in\C$. Start \eqref{rt} at any $(r_0,t_0)\in\C^2$
with $x_n=A_{i(n)}r_n-2t_n$. The set of initial conditions for which
\begin{equation}\label{trapped}
 \min_{1\le j\le3}|A_jr_n-2t_n|\le2\quad\text{for every } n\ge0
\end{equation}
has four-dimensional Lebesgue measure zero.
\end{lem}

\begin{proof}
On $r\ne0$ use the measure
\[
 \dd\mu=|r|^{-4}\dd A(r)\dd A(t).
\]
Set $f_i(r,t)=(rx,tx+1)$, where $x=A_i r-2t$, and let $F_n$ denote
the composition of the first $n$ steps. The complex Jacobian
determinant of $f_i$ is $2x^2$. At a point with $rx\ne0$ the real
Jacobian and the weight therefore give $f_i^*\dd\mu=4\dd\mu$.
A point $(r',t')$ with $r'\ne0$ has at most two inverse images, since
\[
 x^2=A_i r'-2t'+2,\qquad (r,t)=(r'/x,(t'-1)/x).
\]
The change of variables formula with multiplicities gives
\begin{equation}\label{pull}
 \mu(F_n^{-1}D)\le2^{-n}\mu(D)
       \quad\text{for every measurable }D\subset\{r\ne0\}.
\end{equation}
Each $f_i$ has nonzero Jacobian on an open dense set and is dominant.
In particular $r_n$ is a nonzero polynomial in the initial variables.
We discard the null set where some $r_n$ vanishes.

\smallskip
\noindent\emph{Visits away from the line $r=0$.}
For any $\eps>0$ the set
\[
 D_\eps=\{(r,t):|r|\ge\eps,\ \min_j|A_jr-2t|\le2\}
\]
has finite $\mu$-measure. Its fiber over $r$ is a union of at most three
disks of radius one, and the radial integral is bounded by a constant
times $\int_\eps^\infty s^{-3}\dd s$. By \eqref{pull}, the sum of
$\mu(F_n^{-1}D_\eps)$ over $n$ is finite. Thus almost every orbit
visits $D_\eps$ only finitely often. Taking $\eps=1/l$ for positive
integers $l$, we see that almost every initial condition satisfying
\eqref{trapped} must have $r_n\to0$.

\smallskip
\noindent\emph{Successive minima near the line.}
We show that the latter possibility also defines a null set under
\eqref{trapped}. On such an orbit the sequences $r_n,t_n,x_n$ are
bounded. Introduce
\begin{equation}\label{Hn}
 H_n=\frac{t_n^2-1}{r_n^2}
     =H_0+\sum_{\ell=1}^n\frac{A_{i(\ell-1)}}{r_\ell}.
\end{equation}
Indeed, $t_{n+1}^2-1=x_n^2(t_n^2-1)+x_nA_{i(n)}r_n$.
It suffices to work with the orbits for which
$|H_0|\le M$ and $\sup_n|x_n|\le M$ for one fixed integer $M\ge2$,
and then take a countable union. Constants below may depend on $M$
and the three coefficients.

Since $r_n$ tends to zero without vanishing, there are infinitely many
$n$ for which
\[
 \rho=|r_n|<m=\min_{0\le l<n}|r_l|.
\]
At any sufficiently large such $n$, put $b=|r_{n-1}|$. We have
$\rho\le1$ and, by \eqref{Hn},
\begin{equation}\label{firstdisk}
 |t_n^2-1|\le Cn\rho,\qquad |H_{n-1}|\le Cn/m .
\end{equation}
The second estimate uses $m\le1$ for large $n$.
As $|x_{n-1}|=\rho/b<1$ and $b\to0$, the relation
$2t_{n-1}=A_{i(n-1)}r_{n-1}-x_{n-1}$ gives $|t_{n-1}|\le3/4$.
Hence $|H_{n-1}|\ge(7/16)b^{-2}$, so $m\le Cnb^2$.
Starting at any index attaining $m$, the bound on $|x_l|$ gives
$b\le M^n m$. Combining these inequalities gives
$b\ge(CnM^n)^{-1}$. The identity
\[
 t_n-1-\tfrac12 A_{i(n-1)}r_n=-\tfrac12 x_{n-1}^2
\]
now yields
\begin{equation}\label{seconddisk}
 |t_n-1-\tfrac12 A_{i(n-1)}r_n|
          \le C n^2 M^{2n}\rho^2.
\end{equation}

\smallskip
\noindent\emph{Summability.}
Let $D_n'$ consist of the pairs $(r,t)$ with $0<|r|=\rho\le1$
satisfying the first inequality in \eqref{firstdisk} and
\eqref{seconddisk} in place of $(r_n,t_n)$.
At least one of $|t-1|,|t+1|$ is at least one. The first constraint
therefore confines $t$ to two disks of radius $Cn\rho$. The second
gives one disk of radius $Cn^2M^{2n}\rho^2$. Using the smaller area
bound at each $\rho$ gives
\[
 \mu(D_n')\le C\int_0^1
 \min\{n^2\rho^2,n^4M^{4n}\rho^4\}\,\rho^{-3}\dd\rho
 \le C_M n^3 .
\]
For the last bound, split at $\rho=(nM^{2n})^{-1}$.
By \eqref{pull} the measures of $F_n^{-1}D_n'$ are summable.
Every orbit under consideration must visit these targets at infinitely
many successive minima, a null event. This proves the lemma because
$\mu$ and Lebesgue measure have the same null sets off $r=0$.
\end{proof}

\begin{prop}\label{finite}
The projective spectrum has Fubini--Study volume zero, and
$S=\overline{\bigcup_{m\ge1} S_m}$.
\end{prop}
\begin{proof}
Fix $\bw$ with nonzero entries. The change of variables
$(u,y)\mapsto(r_0,t_0)$ has holomorphic inverse
\begin{equation}\label{inverse}
 y=\frac{r_0}{t_0^2-1},\qquad u=t_0y
\end{equation}
on $r_0(t_0^2-1)\ne0$. By Theorem~\ref{factor} and
Lemma~\ref{volume}, almost every $(u,y)$ in this slice gives a resolvent
point. The omitted algebraic hypersurfaces have measure zero.
Applying Fubini's theorem in the projective chart $w_1=1$ and adding
its null complement gives the volume assertion.

Suppose $[z]$ lies outside the closure of the finite-level spectra.
By Theorem~\ref{factor} we need only treat points of $U_*$. Then
$\Delta\ne0$. Fix $\bw$ as above and take a small ball $D$ about
$(r_0,t_0)$ with closure in the coordinate domain of \eqref{inverse}
and avoiding all the finite-level spectra. By \eqref{detpoly},
\[
 g_n=2^{-n}\log|r_n|
\]
is harmonic on $D$. The functions $g_n$ have a common upper bound there.
Indeed, $1+\|F_{n+1}\|\le C(1+\|F_n\|)^2$ pointwise with $C$ independent
of $n$, and $F_0$ is bounded on the ball.

At each resolvent point in $D$, \eqref{align} gives
\begin{equation}\label{inc}
 g_{n+1}-g_n=2^{-n-1}\log|h_n/k_n|.
\end{equation}
By \eqref{decay} the logarithms on the right are bounded at that point.
Thus $g_n$ has a limit there, and the limit is positive because
$|r_n|=|e_n|^{-1}\ge C^{-1}\exp(c\,2^n)$.
These resolvent points are dense in $D$ by the slice assertion above.

Choose $C_0$ larger than the common upper bound of $g_n$. At one
resolvent point the positive harmonic functions $C_0-g_n$ are bounded.
Harnack's inequality and interior estimates give relative compactness
for uniform convergence on compact subsets. The pointwise limits on the
dense set determine every subsequential limit. Consequently $g_n$
converges locally uniformly on $D$ to a nonnegative harmonic function
$g$. Since it is positive at a resolvent point, the minimum principle
gives $g>0$ on $D$.

Now fix any point of $D$. We have
\[
 2^{-n}\log|x_n|=2g_{n+1}-g_n\longrightarrow g>0 .
\]
In particular, $|x_n|>2$ for every sufficiently large $n$.
Once a fixed coordinate $|X_{n,j}|$ exceeds $2$ in this range, it
continues to do so by \eqref{iterX}. Three consecutive steps use all
three indices, so the minimum modulus eventually exceeds $2$.
Theorem~\ref{factor} puts the point in $\Om$. This proves the
nontrivial containment. The other follows from $S_m\subset S$ and
closedness of $S$.
\end{proof}

\Needspace{5\baselineskip}
\begin{cor}\label{haus}
The sets $S_m$ converge to $S$ in Hausdorff distance for the
Fubini--Study metric.
\end{cor}
\begin{proof}
Given $\eps>0$, compactness and Proposition~\ref{finite} give a finite
$\eps$-net for $S$ with centers in the union of the $S_m$. The sets
increase, so one level contains all the centers.
\end{proof}

\subsection{Normality of the polynomial factor}
Let $\jf(T)$ denote the locus in $\C^3$ where the maps
$\bx\mapsto[1:T^n\bx]\in\PP^3$ do not form a normal family on any
neighborhood. This definition concerns only the affine source.

\begin{thm}\label{affine}
One has $\jf(T)=\KK$. In particular,
$S\cap U_*=X^{-1}(\jf(T))$.
\end{thm}
\begin{proof}
First consider an orbit outside $\KK$. After finitely many steps,
on a neighborhood of the point the minimum modulus is at least
$2+\delta$ for some $\delta>0$. Restart the count at that step,
using the current cyclic order. Write $X_{n,j}$ for the three
coordinates with their original labels as in \eqref{iterX} and
$m_n=\min_j|X_{n,j}|$. We have $m_{n+1}\ge m_n^2-2$, in particular
$m_{n+1}-2\ge4(m_n-2)$. Set $P_0=1$, $P_{n+1}=x_nP_n$. Then
\[
 \frac{X_{n,j}}{P_n}=X_{0,j}-2\sum_{\ell=1}^n P_\ell^{-1}.
\]
These quotients converge locally uniformly since
$|P_\ell|\ge(2+\delta)^\ell$. Their three limits cannot vanish
simultaneously. Their pairwise differences are constant in $n$, so
only the diagonal requires attention. There
\[
 \frac{X_{n,1}}{P_n}=X_{0,1}\prod_{\ell=0}^{n-1}
             (1-2/X_{\ell,1}^2)
\]
has nonzero limit by the growth of $m_\ell$. Dividing all four
homogeneous coordinates by $P_n$ and restoring the cyclic order proves
normality, with all limit maps for $n\to\infty$ taking values at infinity.

Conversely, every $\bx\in\C^3$ occurs as $X(z)$ with $[z]\in U_*$.
Take $r_0=1$, choose $t_0\ne\pm1$ so that $\bx_j+2t_0\ne0$ for all $j$,
and put $w_j=(\bx_j+2t_0)^{-1}$. Use \eqref{inverse} for $u,y$.
Approximating this lift by resolvent points shows that the escaping
points are dense in $\C^3$. For $\bx\in\KK$, approximating the same
lift by points of $S_m$ and using \eqref{detpoly} shows that points
eventually mapping to $(2,2,2)$ are dense in $\KK$.
At each such eventually fixed point, a locally uniform limit of a
subsequence with indices tending to infinity would have to equal
$[1:2:2:2]$ there and take values at infinity on a dense set. This is
impossible by continuity. Closedness of the nonnormality locus concludes
the proof.
\end{proof}

\section{The Julia set of the cubic map}\label{dynamics}

\subsection{The iterates on the resolvent set}
We continue to use the coordinates \eqref{coords}. Write
$\widehat R$ for the lift $\RR$ conjugated by that linear change of
coordinates. Put
\[
 q_n=d_n^2-e_n^2,\qquad V_n=(d_n,e_n,q_n\sigma^n\bw).
\]
In particular $V_0=(u,y,\bw)/\Delta$. It is essential to keep track of
the scalar discarded by projectivization.

\begin{lem}\label{lift}
On $\Om$ we have
\begin{equation}\label{exact}
 \widehat R(V_n)=q_n h_n V_{n+1},\qquad
 q_{n+1}=\frac{d_n(d_n-2k_nq_n)}{h_n}.
\end{equation}
In particular, $I_\infty\cap\Om=\bigcup_{n\ge1}\{[z]\in\Om:q_n=0\}$.
\end{lem}
\begin{proof}
The second identity follows from $d_{n+1}-e_{n+1}=d_n$ and
\eqref{rec}. The first two coordinates of $\widehat R(V_n)$ are
\[
 q_n\big[d_n-k_n(2d_n^2-e_n^2)\big],\qquad q_n k_ne_n^2 .
\]
The last triple is $q_n d_n(d_n-2k_nq_n)\sigma^{n+1}\bw$.
These formulas prove the first identity even at $q_n=0$.
On $\Om$ each $h_n$ is nonzero and $q_0=1/\Delta\ne0$.
If all $q_n$ are nonzero, then all $V_n$ are nonzero and \eqref{exact}
gives the projective iterates. At a first vanishing $q_n$ either $V_n=0$
or $\widehat R(V_n)=0$. In both cases an iterate of the lift vanishes.
\end{proof}

The next one-parameter variation will also give the geometry of the
exceptional sets. Starting with any $\Delta\ne0$, for $s$ near $0$ set
\begin{equation}\label{shift}
 \begin{split}
 w_j(s)&=\frac{w_j}{1+2s w_j},\\
 (u(s),y(s))&=\frac{(d_0+s,e_0)}{(d_0+s)^2-e_0^2}.
 \end{split}
\end{equation}
These formulas specify a holomorphic curve of representatives through
the given one. They apply to zero weights as well. Substitution into
\eqref{rec} gives
\begin{equation}\label{translation}
 d_n(s)=d_n+s,\qquad e_n(s)=e_n,\qquad
 h_n(s)=\frac{h_n}{1+2s k_n}
\end{equation}
up to and including the first vanishing $h_n$, if there is one.
Indeed, the formulas hold at level zero, and
$k_n(s)/h_n(s)=k_n/h_n$ whenever $h_n\ne0$.
At a resolvent point the curve stays in $\Om$ for small $s$, so
$\infd(s)=\infd+s$.

\begin{prop}\label{onomega}
In the resolvent set,
\begin{equation}\label{zeros}
 E\cap\Om=\{[z]\in\Om:\infd=0\}\ \cup\
                 \bigcup_{n\ge1}\{[z]\in\Om:q_n=0\}.
\end{equation}
For $l=0,1,2$ one has, locally uniformly on $\Om\setminus E$,
\begin{equation}\label{limits}
 R^{3m+l}[z]\ \longrightarrow\ \triple{1/\infd}{0}{\sigma^l\bw}
                    \qquad(m\to\infty).
\end{equation}
\end{prop}
\begin{proof}
Since $\Om$ is open, it suffices to take the relative closure of
$I_\infty\cap\Om$. By Proposition~\ref{criterion}, $q_n\to\infd^2$
locally uniformly. Hence zeros with unbounded indices can only
accumulate in $\{\infd=0\}$. If $\infd=0$, take $s_n=-d_n+e_n$ in
\eqref{shift}. Then $s_n\to0$ and $q_n(s_n)=0$ for all sufficiently
large $n$. Lemma~\ref{lift} proves \eqref{zeros}.
Away from these sets we may projectivize $V_n$ and pass to the limit
in each residue class, which proves \eqref{limits}.
\end{proof}

\subsection{The finite-level spectra and extended indeterminacy}

\begin{prop}\label{finiteE}
For every $m\ge1$ one has $S_m\subset E$.
\end{prop}
\begin{proof}
Suppose $S_m\setminus E$ is nonempty. We can choose a point $p$
of this set with $w_1w_2w_3\ne0$ and with the three weights not all
equal. In fact $\det B_m$ is monic in $u$ for fixed $(y,\bw)$.
On a sufficiently small circle around the given root containing no
other distinct roots, small perturbations of $(y,\bw)$ preserve the
number of roots inside, counted with multiplicity. As $E$ is closed,
we may make the choice within its complement.

Take a connected neighborhood $U$ of $p$ in $\PP^4\setminus E$ on
which the three weights are nonzero, and normalize $w_1=1$ initially.
Starting from these representatives, use \eqref{schur} at every step,
writing $(u_n,y_n,\sigma^n\bw)$ for the result. This is possible
throughout $U$. Indeed, any zero of $\ap$ has vanishing second
homogeneous iterate by \eqref{cubic}, so all such encounters are
excluded by \eqref{orbit}. In particular the functions
\[
                   u_n/(2k_n)
\]
are holomorphic on $U$ and omit $0$ and $1$.
Montel's theorem gives normality as maps to the Riemann sphere.
One may apply the one-variable theorem on coordinate disks in a
polydisk, with the same equicontinuity bound on smaller disks, and
then vary the coordinates one at a time. Since $k_n$ is periodic in
$n$ and nowhere zero on $U$, the family $\{u_n\}$ is also normal.

On $U\cap\Om$ the normalization in \eqref{schur} and
Lemma~\ref{lift} give $u_n=d_n/q_n\to1/\infd$. By
Propositions~\ref{finite} and \ref{onomega} this is a finite nonzero
limit on a dense open subset of $U$. All spherical subsequential
limits therefore agree on $U$. It follows that the whole sequence
converges locally uniformly in the spherical metric. Its limit cannot
be zero at $p$. Otherwise the limit is finite in a small neighborhood
of $p$, where the convergence becomes locally uniform in the Euclidean
metric. Hurwitz's theorem applied to the nonvanishing $u_n$ forces a
zero limit throughout this neighborhood, contradicting the dense
set of nonzero values. Equivalently, one may restrict to a complex
line through $p$ and a nearby point of $U\cap\Om$.

At $p$, the finite Schur complements reduce singularity on level $m$
to $u_{m-1}^2=y_{m-1}^2$ on level one. Equation~\eqref{sums} gives
$u_n+y_n=0$ for every $n\ge m$. Then $v_n=1/u_n$ satisfies
\begin{equation}\label{linear}
                 v_{n+1}=2v_n-1/k_n,\qquad n\ge m .
\end{equation}
The spherical limit of $u_n(p)$ is nonzero, possibly infinite, so
$v_n(p)$ has a finite limit. It follows that $1/k_n=2v_n-v_{n+1}$
converges at $p$. This periodic sequence can converge only if the three
weights coincide, contrary to the choice of $p$.
\end{proof}

\begin{proof}[Proof of Theorem~\ref{main}]
By Propositions~\ref{finite} and \ref{finiteE} and closedness of $E$
we have $S\subset E$. The point $[1:3:1:0:0]$ in the introduction
makes this inclusion strict. By \eqref{limits} the iterates form a
normal family on $\Om\setminus E=\PP^4\setminus E$, proving
\eqref{main-eq}. For $\RR^{\,k}$ the indeterminacy sets are
$I_{kn}$, whose union is $I_\infty$ since the sets are increasing.
The corresponding subfamily is still normal off $E$.

It remains to verify the volume assertion. In a local chart the zero
sets on the right of \eqref{zeros} are defined by $\infd$ and by
$d_n\pm e_n$. Along \eqref{shift} each of these functions has derivative
one in the indicated representatives. Rescaling a representative
changes the derivative at a zero only by a nonzero factor. Thus all
nonempty zero sets are smooth complex hypersurfaces of $\Om$.
Their countable union has volume zero. The spectral part has volume
zero by Proposition~\ref{finite}.
\end{proof}

\section{Dirichlet boundary conditions in the resolvent set}\label{dirichlet}

We now give an operator interpretation of both terms in \eqref{zeros}.
Throughout this section $[z]\in\Om$. In the ordering of
Lemma~\ref{path}, let $\Mdir_n$ be the principal matrix on the
vertices $2,\ldots,N_n-1$ of $M_n$ for $n\ge1$. Jacobi's identity for
complementary principal minors gives
\begin{equation}\label{jacobi}
 q_n=\det G_n=\frac{\det\Mdir_n}{\det M_n}.
\end{equation}
For completeness this follows by taking the determinant of the endpoint
Schur complement when the interior block is invertible, and by continuity
in the remaining cases.

\subsection{The left endpoint of the half-line}
On $\ell^2(\N)$, with indices starting at $1$, define $M_+$ by the
same edge and diagonal rule as in Lemma~\ref{path}. This bounded
tridiagonal operator has first diagonal entry $u$. Write $P$ for the
projection onto $\delta_1^\perp$ and let
$\Mdir_+=P M_+|_{\delta_1^\perp}$. The rightmost diagonal entry of
$M_n$ can differ from the one in the compression of $M_+$.
Only stabilization on finitely supported vectors will be needed.

\begin{lem}\label{halfline}
The operator $M_+$ is invertible and
\begin{equation}\label{left}
 \infd=(M_+^{-1}\delta_1)_1.
\end{equation}
Moreover, $\infd=0$ if and only if $\ker\Mdir_+\ne\{0\}$.
In that case the kernel is one-dimensional and its vectors decay
exponentially.
\end{lem}

\begin{proof}
Embed $\C^{N_n}$ as the first coordinates of $\ell^2(\N)$, and let
$L_n=M_n\oplus I$ on this decomposition. On each finitely supported
vector $L_n$ and $L_n^*$ agree eventually with $M_+$ and $M_+^*$,
respectively. Uniform boundedness gives strong convergence of both
sequences. By \eqref{uniform}, $\sup_n\|L_n^{-1}\|<\infty$.
Thus $M_+$ and $M_+^*$ are bounded below by the same positive
constant. The range of $M_+$ is closed and dense, proving invertibility.
The identity
\[
 L_n^{-1}-M_+^{-1}=L_n^{-1}(M_+-L_n)M_+^{-1}
\]
gives strong convergence of the inverses. Taking the first entries
proves \eqref{left}.

Put $g=M_+^{-1}\delta_1$. If $g_1=0$, then $g$ is a nonzero element
of $\ker\Mdir_+$, regarded as a subspace of $\delta_1^\perp$.
Conversely if $f$ is a nonzero element of that kernel, $M_+f$ is a
scalar multiple of $\delta_1$, with nonzero scalar by invertibility.
Hence $f$ is a multiple of $g$ and $g_1=0$.
The same geometric series used in the proof of
Proposition~\ref{criterion}, with $M_+$ in place of $M_n$, gives
$|g_j|\le C\exp(-cj)$ for some $C,c>0$.
\end{proof}

\begin{proof}[Proof of Theorem~\ref{boundary}]
Equation~\eqref{jacobi} and Lemma~\ref{lift} give the first assertion
of \eqref{boundary-eq}. The second follows from Lemma~\ref{halfline},
Proposition~\ref{onomega} and Theorem~\ref{main}.

Suppose $[z]\in(E\cap\Om)\setminus I_\infty$. Then $\infd=0$ and all
$q_n\ne0$. No $e_n$ can vanish, since otherwise $d_j$ would be
constant for $j\ge n$ and thus equal to zero, giving $q_n=0$.
By \eqref{rec} and \eqref{decay} we have
$|e_{n+1}|\le C|e_n|^2$ for large $n$.
In particular, the successive absolute ratios are eventually at most
$1/2$, so
\[
 |d_n|=\left|\sum_{j>n}e_j\right|\le2|e_{n+1}|=O(|e_n|^2).
\]
It follows that $d_n/e_n\to0$ and $q_n/e_n\to0$. Dividing $V_n$ by
$e_n$ gives the limit $\triple{0}{1}{0}$, which in the original
coordinates is $[0:1:0:0:0]$.

The smoothness argument in the proof of Theorem~\ref{main} shows that
each finite locus is the union of the two smooth zero sets of $d_n-e_n$
and $d_n+e_n$, omitting any empty set. The half-line locus is the
smooth zero set of $\infd$. The union is nonempty and each of its
hypersurfaces has complex dimension three. Countable stability of
Hausdorff dimension gives the stated dimension.
\end{proof}

\begin{rem}\label{fiber}
The variation \eqref{shift} also describes the accumulation in
\eqref{boundary-eq}. For small $s$, the exceptional parameters on
the curve are precisely the values in its parameter disk of the form
\[
              -d_n+e_n,\qquad -d_n-e_n\quad(n\ge1),
              \qquad -\infd.
\]
The two sequences converge to $-\infd$. Near any point of
$\Om\setminus\calD_+$, only finitely many $\calD_n$ occur, by local
uniform convergence of $q_n$ to $\infd^2$. On $U_*$ the curve keeps
$X$ fixed, since $X_j=(1/w_j-2d_0)/e_0$. Thus the polynomial factor
detects invertibility but does not distinguish all Julia points of the
original map from Fatou points.
\end{rem}

\section{Backward orbits of two explicit sets}\label{backward}

Let $L=S_0=\{[z]:u+y=0\}$, the spectrum on the constant functions.
For a subset $Y\subset\PP^4$ put $P_0(Y)=Y$ and
\begin{equation}\label{admissible}
 P_l(Y)=\{[z]:\ap(R^j[z])\ne0\ (0\le j<l),\ R^l[z]\in Y\}
                  \qquad(l\ge1).
\end{equation}
The condition on $\ap$ is imposed before each step, with no restriction
on future iterations after the orbit reaches $Y$. In particular the
initial point may belong to $E$. Define
\[
 b(z)=\min\{|u|,|u-2w_1|,|u-2w_2|,|u-2w_3|\},\qquad
 W=\{[z]:2|y|<b(z)\}.
\]

\begin{thm}\label{back}
With the restriction in \eqref{admissible}, we have
\begin{equation}\label{backeq}
 S=\overline{\bigcup_{l\ge0}P_l(L)},\qquad
 \FF(R)=\bigcup_{l\ge0}P_l(W).
\end{equation}
\end{thm}

\begin{proof}
Since $L\subset S_1$, the finite-level Schur complement gives
$P_l(L)\subset S_{l+1}$. For the reverse inclusion after closure it
suffices by Proposition~\ref{finite} to approximate each point of each
$S_m$. As in Proposition~\ref{finiteE}, monicity in $u$ allows us to
work with $yw_1w_2w_3\ne0$. If $\Delta=0$, either $u=-y$, or $u=y$
and a small variation of $w_1$ ensures $\ap\ne0$. In the second case
\eqref{sums} sends the perturbed point to $L$.

Suppose next that $\Delta\ne0$ and that $h_n$ is the first zero in
the determinant recursion. Then $e_n\ne0$ and $d_n=1/(2k_n)$.
The identities \eqref{translation} apply through this index. In
particular $h_n(s)=0$ and no earlier $h_j(s)$ vanishes for small $s$.
Avoiding finitely many values of $s$ we may assume
\[
       (d_j+s)^2-e_j^2\ne0,\qquad d_j+s\ne0
                 \quad (0\le j\le n).
\]
For clarity, use the perturbed values in the rest of this paragraph
and drop the argument $s$. The algebra of \eqref{exact} applies for
$j<n$, since it uses only the inverses of $M_j$ and $M_{j+1}$.
It gives $u_j=d_j/q_j$, $y_j=e_j/q_j$ through step $n$, with
$u_j(u_j-2k_j)\ne0$ for $j<n$. At step $n$ we have
\[
 d_n-2k_nq_n=2k_ne_n^2\ne0,\qquad
             u_n^2-y_n^2-2k_nu_n=0 .
\]
Thus the next Schur step is allowed. By \eqref{sums},
$u_{n+1}-y_{n+1}=0$ and $u_{n+1}+y_{n+1}=1/d_n=2k_n$.
Both $u_{n+1}$ and $y_{n+1}$ therefore equal $k_n$.

One further step reaches $L$ provided $k_n(s)\ne2k_{n+1}(s)$.
In terms of the original weights, equality would require
\[
               1/k_{n+1}+2s=2/k_n+4s .
\]
Excluding at most one more value of $s$ gives a sequence of points of
$P_{n+2}(L)$ tending to the original point. This proves the first
formula. In contrast the point $[1:3:1:0:0]\in\Om$ has a defined
image $[-1:1:0:0:0]\in L$, proving strictness for unrestricted
inverse images.

For the second formula, let $z'$ denote the representative in
\eqref{schur}. Taking half the sum and half the difference in
\eqref{sums} yields on $W$
\[
 \max\{|u'-u|,|y'|\}\le |y|^2/b(z),\qquad
                   b(z')\ge b(z)-|y|^2/b(z).
\]
Thus $2|y'|<b(z')$ and $W$ is forward invariant. Each $P_l(W)$ is
open and disjoint from $I_\infty$, hence also from $E$.
Conversely, for a Fatou point all three limits in \eqref{limits}
belong to $W$ by \eqref{decay}. The orbit eventually enters $W$,
and no step encounters a zero of $\ap$.
\end{proof}

\section{The additional Julia points in a real spectral gap}\label{gap}

A single line exhibits both types of exceptional behavior in
Theorem~\ref{boundary}. Consider
\[
 \gamma(s)=[s-\tfrac12:3:\tfrac12:\tfrac12:\tfrac12],
                       \qquad s\in\R.
\]
Here $u=s+1$, $y=3$ and $\bw=(1,1,1)$. We use the ambient Julia set
of $R$, since this line is not invariant.

\begin{prop}\label{real}
Let $J_l$ be the lower shift on $\C^l$ and let $s_n$ be the least
singular value of $I+3J_l$ for $l=2^n-1$, $n\ge1$. Then
\begin{align*}
 \gamma^{-1}(S)&=[-4,-2]\cup[2,4],\\
 \gamma^{-1}(\JJ(R)\setminus S)&=\{0\}\cup\{\pm s_n:n\ge1\}.
\end{align*}
The numbers $s_n$ decrease strictly to zero. The points
$\gamma(\pm s_n)$ have terminating orbits, whereas $\gamma(0)$
has an infinite orbit converging to $[0:1:0:0:0]$.
\end{prop}

\begin{proof}
The three coordinates in \eqref{X} equal $(s^2-10)/3$. On the real
diagonal of \eqref{T}, the condition for membership in $\KK$ is that
this value lie in $[-2,2]$, which gives the first formula.

The interior path of $M_n$ has diagonal $s$ and successive edge
weights $1,3,1,\ldots,3,1$ (just $1$ for $n=1$). Ordering odd
vertices of the interior path before even vertices gives
\[
 \Mdir_n=
 \begin{pmatrix}sI&D_l\\ D_l^\tp&sI\end{pmatrix},
                 \qquad D_l=I+3J_l,\quad l=2^n-1.
\]
Its zeros as a function of $s$ are the singular values of $D_l$
and their negatives. The singular values of $3J_l$ consist of $l-1$
copies of $3$ and one zero. The singular-value perturbation inequality
therefore puts all except the least singular value of $D_l$ in
$[2,4]$. The least is positive and at most one.

Since $D_l^{-1}=\sum_{j=0}^{l-1}(-3J_l)^j$, the lower left entry gives
$s_n\le3^{1-l}$. Conjugating the inverse by alternating signs makes
every entry on and below the diagonal positive. A norm-maximizing
unit vector may then be chosen entrywise nonnegative. Padding this
vector with zeros in the larger matrix preserves the old output
coordinates and produces a strictly positive new coordinate.
The inverse norm increases strictly, proving the claim about $s_n$.
Theorem~\ref{boundary} now accounts for every finite Dirichlet zero
in $\Om$ along the line.

For the half-line term, \eqref{rec} with $k_n=1$ gives the invariant
\[
 (1-2d_n)^2-4e_n^2=(1-2d_0)^2-4e_0^2
                  =1-\frac{4s}{(s+1)^2-9}.
\]
On $\Om$, the condition $\infd=0$ forces $s=0$ by \eqref{decay}.
At $s=0$, \eqref{schur} gives $u_n=1$ and $y_{n+1}=-y_n^2$, with
$y_0=3$. Thus all Schur steps are allowed. Since $u_n^2-y_n^2\ne0$,
\eqref{exact} gives $d_n=u_n/(u_n^2-y_n^2)\to0$. Hence this point
lies in $\calD_+$ but in no $\calD_n$. The orbit limit also follows
directly from $|y_n|\to\infty$.
\end{proof}

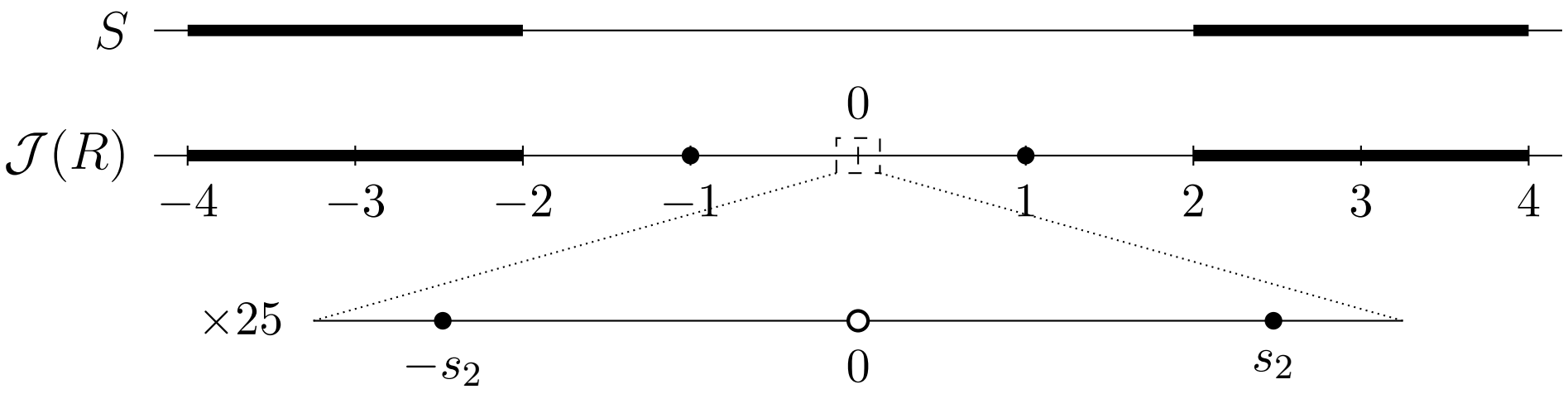
\begin{figure}[ht]
\centering
\begin{tikzpicture}[x=1.34cm,y=1cm]
\foreach \j/\labelx in {1/S,0/\JJ(R)}{
 \draw[thin] (-4.2,\j)--(4.2,\j);
 \draw[line width=2.6pt] (-4,\j)--(-2,\j) (2,\j)--(4,\j);
 \node[left] at (-4.24,\j) {$\labelx$};}
\foreach \s in {-4,-3,-2,-1,1,2,3,4}{
 \draw (\s,-.08)--(\s,.08);
 \node[below] at (\s,-.09) {\small $\s$};}
\foreach \s in {-1,1} \fill (\s,0) circle (2pt);
\draw[dashed,thin] (-.13,-.14) rectangle (.13,.14);
\draw[thin] (0,-.07)--(0,.07);
\node[above] at (0,.15) {\small $0$};
\draw[thin,densely dotted] (-.13,-.14)--(-3.25,-1.32)
                 (.13,-.14)--(3.25,-1.32);
\draw[thin] (-3.25,-1.32)--(3.25,-1.32);
\foreach \s in {-2.477875,2.477875}
 \fill (\s,-1.32) circle (2pt);
\node[below] at (-2.477875,-1.41) {\small $-s_2$};
\node[below] at (2.477875,-1.41) {\small $s_2$};
\draw[fill=white,thick] (0,-1.32) circle (2.25pt);
\node[below] at (0,-1.41) {\small $0$};
\node[left] at (-3.32,-1.32) {\small $\times 25$};
\end{tikzpicture}
\caption{The spectrum and the Julia set along $\gamma$. The thick
segments are the spectral bands. The first pair of finite Dirichlet
zeros is at $\pm1$. Enlarging the interval $[-0.13,0.13]$ shows
the next pair, at $\pm s_2$. The open circle is the half-line zero.
Pairs with $n\ge3$ are omitted.}
\label{gapfig}
\end{figure}

\par\bigskip
\Needspace{10\baselineskip}
\noindent\textbf{Acknowledgments.} The work in this paper is partially supported by the
National Natural Science Foundation of China (Grant No.~12271090) and the
Jiangsu Provincial Scientific Research Center of Applied Mathematics
(Grant No.~BK20233002).

\medskip
\noindent\textbf{Data Availability.} Data sharing is not applicable to this article as no
datasets were generated or analyzed during the current study.

\medskip
\noindent\textbf{Conflict of interest.} On behalf of all authors, the corresponding
author states that there is no conflict of interest.

\medskip
\noindent\textbf{AI Use Disclosure.} 
OpenAI’s Codex assisted with organizing the arguments, perform finite-level checks, drafting the English text and preparing the \LaTeX{} manuscript. The authors take full responsibility for the final manuscript, including all mathematical arguments and conclusions.


\clearpage
\begin{thebibliography}{99}

\bibitem{BG}
L. Bartholdi and R. I. Grigorchuk,
\href{https://arxiv.org/abs/math/9910102}{\emph{On the spectrum of Hecke type operators related to some fractal groups}},
Proc. Steklov Inst. Math. \textbf{231} (2000), no.~4, 1--41.

\bibitem{DGL}
N.-B. Dang, R. Grigorchuk and M. Lyubich,
\href{https://arxiv.org/abs/2010.00675}{\emph{Self-similar groups and holomorphic dynamics: renormalization, integrability, and spectrum}},
Arnold Math. J. \textbf{9} (2023), no.~4, 505--597.

\bibitem{GY}
B. Goldberg and R. Yang,
\href{https://doi.org/10.7900/jot.2020sep27.2329}{\emph{Self-similarity and spectral dynamics}},
J. Operator Theory \textbf{87} (2022), no.~2, 355--388.

\bibitem{IAS}
N. Goncharuk, M. Putinar, Z. \v{S}uni\'c, R. Yang and T. Zheng,
\href{https://www.ias.edu/sites/default/files/Yang\%20group\%20IAS\%20report.pdf}{\emph{Joint spectra, self-similarity, and Julia sets}},
Summer Collaborators activity report, Institute for Advanced Study,
Princeton, 2025.

\bibitem{GLN}
R. Grigorchuk, D. Lenz and T. Nagnibeda,
\href{https://doi.org/10.1007/s00208-017-1573-8}{\emph{Spectra of Schreier graphs of Grigorchuk's group and Schroedinger operators with aperiodic order}},
Math. Ann. \textbf{370} (2018), no.~3--4, 1607--1637.

\bibitem{GN}
R. Grigorchuk and V. Nekrashevych,
\href{https://doi.org/10.3934/jmd.2007.1.323}{\emph{Self-similar groups, operator algebras and Schur complement}},
J. Mod. Dyn. \textbf{1} (2007), no.~3, 323--370.

\bibitem{GrY}
R. Grigorchuk and R. Yang,
\href{https://arxiv.org/abs/1605.01547}{\emph{Joint spectrum and the infinite dihedral group}},
Proc. Steklov Inst. Math. \textbf{297} (2017), 145--178.

\bibitem{LH1}
H. Liu and W. He, \emph{Spectral dynamics for the Basilica group},
\href{https://arxiv.org/abs/2608.18987}{arXiv:2608.18987}, 2026.

\bibitem{LH2}
H. Liu and W. He, \emph{Spectral dynamics for the Basilica group (II)},
\href{https://arxiv.org/abs/2612.28789}{arXiv:2612.28789}, 2026.

\bibitem{Yang09}
R. Yang, \href{https://arxiv.org/abs/0804.0387}{\emph{Projective spectrum in Banach algebras}},
J. Topol. Anal. \textbf{1} (2009), no.~3, 289--306.

\bibitem{Yang23}
R. Yang, \emph{Joint spectrum, group representations, and Julia set},
\href{https://arxiv.org/abs/2301.01634}{arXiv:2301.01634}, 2023.

\bibitem{Yang24}
R. Yang,
\href{https://doi.org/10.1007/978-3-031-51605-4}{\emph{A Spectral Theory of Noncommuting Operators}},
Springer, Cham, 2024.

\end{thebibliography}
\end{document}